\documentclass[runningheads]{llncs}
\usepackage[T1]{fontenc}
\usepackage{graphicx}
\usepackage{tabularx}
\usepackage{pgfplots}
\usepgfplotslibrary{statistics}
\pgfplotsset{compat=1.18}

\usepackage{amsmath,amssymb}

\begin{document}
\title{Effects of Density Changes on a Novel Graph Burning Algorithm}
%
%
\author{Arianne Nantel\inst{1}\and
Arda Utku\inst{1}\and
Erin Meger\inst{1}\orcidID{0000-0003-3392-8211}}
\authorrunning{A. Nantel et al.}
%
\institute{Queen's University, Kingston ON, K7K 2N8, Canada
\email{erin.meger@queensu.ca}}
\maketitle              
\begin{abstract}
Wildfires are an increasingly devastating natural disaster worldwide, posing significant threats to ecosystems, infrastructure, and human life. 
In this extended abstract, we propose a new information diffusion framework, \textit{the Wildfire Burning Model}, combining approaches from Graph Burning and Linear Threshold Models. 
We evaluate the model on four well-studied graph models to assess how network topology affects the $wf(G)$ parameter, measured as the time to fully burn the graph. This model provides interesting future questions in both theoretical graph theory and applied wildfire modelling.

\end{abstract}
\section{Introduction}

As climate change continues to devastate many of the world's forest ecosystems, it is essential to better predict the patterns of destructive wildfires. Many efforts have been made in this field, including mathematical, physics-based, and AI-driven approaches\cite{radke2019firecast} \cite{shaddy2024generative} \cite{STOREY2021105127}. In this extended abstract, we propose the \textit{Wildfire Burning Model}, a novel discrete-time dynamical process, and provide preliminary results on well-studied complex network models \cite{fanbook}. 

The \textit{Wildfire Burning Model} builds on the Graph Burning problem, introduced by Roshanbin in 2017 \cite{roshanbin2017burning}. \emph{Graph Burning} is a deterministic process that describes how information, viruses or data can spread through a network. Each round, a new source of fire is chosen, and the fire spreads to all adjacent unburned nodes. The Burning number of a graph $b(G)$ is the minimum number of turns needed for the entire graph to burn. It was conjectured then recently proven that for any finite connected graph $G$ with $n$ nodes that $b(G) \leq\sqrt{n}$ \cite{norin2024burning}. Determining the burning number of a graph is NP-complete \cite{roshanbin2017burning}. Current research has focused on graph classes and random graphs or introducing game dynamics   \cite{bonato2025between} \cite{BurningGameBill} \cite{devroye2025burning} \cite{omar2022burning}.

In linear threshold models, information cannot pass from one node to another without some additional parameter being surpassed. We define the traditional \emph{Linear Threshold Model} \cite{kempe2003maximizing}. Each vertex $v$ influences its neighbors $w$ based on an edge weight $b({v,w})$. Each vertex is assigned a threshold, $th(v)$.
For any given node to become active, the sum of the weights of all of its active neighbours must be greater than or equal to its threshold.

\section {Algorithm Description}

We introduce the \textit{Wildfire Burning Model}. This model approximates a network of forests, where each node represents a forest with its associated dryness conditions. In our case, we consider an edge between forests to represent the possible transmission of fire. Later, we will model these simulated forests using traditional random graph models $G(n,p)$, Preferential Attachment, Duplication Divergence, and Watts–Strogatz \cite{fanbook}.

Given a simple connected undirected graph $G$, we assign each $v \in V(G)$ a \emph{dryness attribute} $f: V(G) \rightarrow [0,1] \in \mathbb{R}$.  We define $\rho \in [0,1]$ to be the \emph{drying rate} for a forest; this is the proportion by which its dryness increases when a fire is nearby for each nearby fire.
At time $t=0$, we begin the initial ignition of the fire at vertex $u_1$, where $ f(u_1) = \textrm{max}_{v\in V(G)}f(v) $. If there exist multiple vertices satisfying the definition of $u_1$, that is, $ f(u_1) = f(u_2) = \textrm{max}_{v\in V(G)}f(v) $, then one such $u_1$ is chosen uniformly at random. For each subsequent timestep $t\geq 0$. Let $N_B(u)$ be the set of burning neighbours of the vertex $u$. The proportion $|N_B(u)|/|N(u)|$ represents how much heat the forest $u$ is receiving from adjacent forests. The forest $u$ will burn if this ratio exceeds its dryness.
That is for each $u \in V(G)$, the vertex $u$ will catch fire (and become burning) if  
\[\frac{|N_B(u)|}{|N(u)|} \geq 1 - f(u)\] If a vertex $u \in V$ does not meet this threshold, then we say that $u$ increases its dryness by modifying $f(u) += \rho * |N_B(u)|$. In much of this algorithm, we assume arbitrarily that $\rho = 0.05$ unless otherwise stated. The process ends once all $v \in V$ have burned. We define the \emph{wildfire number of the graph} as $wf(G)$ to be the minimum number of steps required for the process to complete, given the initial dryness assigned to $G$. Notice that $wf(G)$ is bounded below by the diameter for any graph $G$.

\section{Results}
For our experimentation, we ran a set of simulations by generating one of four different complex network models: Watts-Strogatz \cite{watts1998collective}, Preferential Attachment \cite{c6770413-f67f-3ae3-9b59-41a5a67cd9c3}, $G(n,p)$ \cite{ae4404c8-950f-367c-a03e-9dddf8622b77}, and Duplication–Divergence \cite{PhysRevE.71.061911}. For each network model, we generated multiple instances with varying parameters, each with 30 nodes, and ran the model 50 times on each graph, measuring $wf(G)$. We implemented the model in Python using NetworkX, set each node's dryness using the pseudo-random Random function \cite{python}, and set $\rho = 0.05$.

\begin{figure}[h!]
    \centering
    \includegraphics[width=0.85\linewidth]{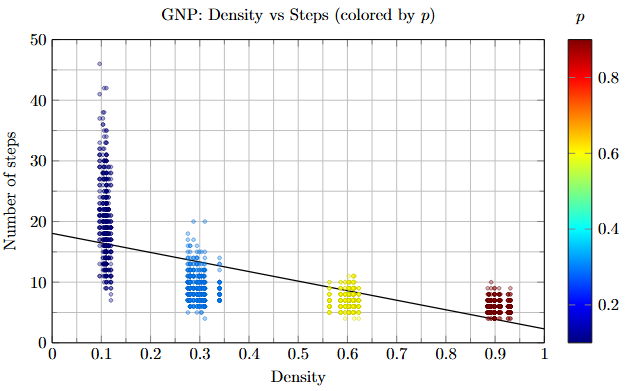}
    \caption{$G(n,p)$ model of $wf(G)$ compared to Density for all tests.}
    \label{fig:GNP}
\end{figure}

\begin{figure}[h!]
    \centering
    \includegraphics[width=0.85\linewidth]{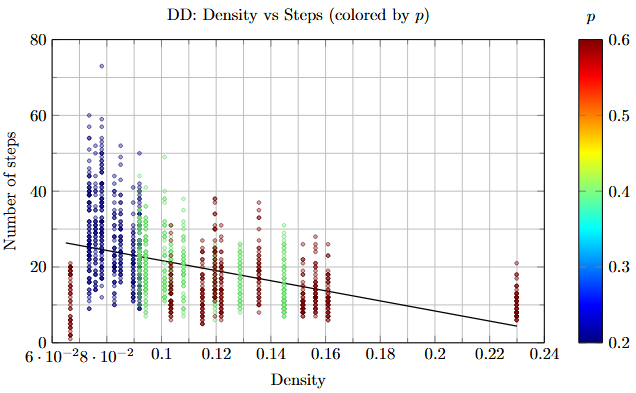}
    \caption{Duplication Divergence model of $wf(G)$ compared to Density for all tests.}
    \label{fig:DD}
\end{figure}

We note the density of the graphs, which measures the proportion of edges to vertices; as the density increases, $wf(G)$ decreases across all models. In Figure~\ref{fig:GNP}, we plot $wf(G)$ against density. When $p$ is small, we observe greater variation in $ws(G)$. For the duplication divergence model, we observe a steeper decrease in $wf(G)$ but consistent variance, as shown in Figure~\ref{fig:DD}.

For the remaining two models, we summarize their results in the following Tables. Overall, as expected, $wf(G)$ decreases as clustering increases, as seen in Table~\ref{table:BA}. In Watts-Strogatz, the clustering is non-monotone as $p$ increases, while maintaining constant regularity at $k=3$. See Table~\ref{table:WS}.

\vspace{-0.5cm}

\begin{table}[t!]\label{table:WS}
\centering
\begin{tabularx}{\columnwidth}{lXXX}
\hline
\textbf{$p$}  & \textbf{Density} & \textbf{Mean $wf(G)$} & \textbf{Standard Deviation} \\
\hline
0.1 \; & 0.068966 & 59.04 & 16.94 \\
0.4\; & 0.068966 & 53.54 & 15.71 \\
0.7 \; & 0.068966 & 48.16 & 15.18 \\
\hline

\end{tabularx}
\caption{Mean and standard deviation of the number of burning steps for simulations on Watts-Strogatz graphs with varying rewiring probability \(p\). The graph density remains constant across all values of \(p\).}
\label{tab:WS}
\end{table}

\begin{table}[t!]\label{table:BA}
\centering
\begin{tabularx}{\columnwidth}{lXXX}
\hline
\textbf{$m$} & \textbf{Density} & \textbf{Mean} & \textbf{Standard Deviation} \\
\hline
2 & 0.128736 & 15.02 & 4.676 \\
5 & 2.64371376 & 9.234 & 2.644 \\
10 & 0.45977 & 7.69 & 2.185 \\
\hline

\end{tabularx}
\caption{Mean and standard deviation of the number of burning steps for simulations on Barabási–Albert graphs. Increasing \(m\), the number of edges each new node adds, increases the graph density and results in faster spread of burning.}
\label{tab:BA}
\end{table}

\pagebreak

\section{Conclusion and Future Work}

This model is highly relevant to Graph Searching, as it extends the well-studied Graph Burning problem by including a linear threshold, allowing broader application. The natural next step, from a theoretical perspective, is to improve the upper bound by leveraging the underlying graph structure for certain families. 

In future models, each edge could model the conditions between individual forests, allowing different values of $\rho$ and simulating a linear threshold model in combination with a network flow problem. Network flow problems are a fundamental research area in combinatorial optimization \cite{ahuja1993network}\cite{fourbills}\cite{williamson2019network}.

Further, applied wildfire modelling would want to find real-world forest data to benchmark the accuracy of this model. These benchmarks could help fine-tune the algorithm parameters (dryness and dryness factors $\rho$) to match real-world fires more closely. To better model real wildfires, the model should next incorporate the three other factors that heavily influence wildfire spread: ignition sources, continuous fuel, and weather. Applying critical node detection algorithms to this model, once calibrated with real-world data, would tell forest fire-fighters which forests are most critical to protect. 

\begin{credits}
\subsubsection{\ackname} Supported by the Natural Sciences and Engineering Research Council of Canada NSERC (2025-05700)and by Queen’s University Research Initiation Grant.

\subsubsection{\discintname}
The authors have no competing interests to declare that are relevant to the content of this article. 
\end{credits}
%
%
%
\pagebreak
\bibliographystyle{splncs04}
\bibliography{mybibliography}

\end{document}